\documentclass[a4paper,12pt]{article}

\usepackage{amsmath,amssymb,amsthm,mathtools}
\usepackage{bm}
\usepackage{enumitem}
\usepackage[hidelinks]{hyperref}

\numberwithin{equation}{section}

\newtheorem{theorem}{Theorem}[section]
\newtheorem{proposition}[theorem]{Proposition}
\newtheorem{lemma}[theorem]{Lemma}
\newtheorem{corollary}[theorem]{Corollary}

\theoremstyle{remark}
\newtheorem{remark}[theorem]{Remark}

\theoremstyle{definition}
\newtheorem{definition}[theorem]{Definition}
\newtheorem{example}[theorem]{Example}

\newcommand{\C}{\mathbb C}
\newcommand{\F}{\mathbb F}
\newcommand{\Irr}{\operatorname{Irr}}
\newcommand{\Aut}{\operatorname{Aut}}
\newcommand{\Tr}{\operatorname{Tr}}

\newcommand{\Img}{\operatorname{Im}}
\newcommand{\Supp}{\operatorname{Supp}}
\newcommand{\Hom}{\operatorname{Hom}}
\newcommand{\End}{\operatorname{End}}

\title{Cyclic Tensor Representations and
Character-Twisted Frobenius--Schur indicators:
Linear Algebra Models and Gelfand Pairs}
\author{Hiroshi Mizukawa}
\date{}

\begin{document}

\maketitle

\begin{abstract}
Let $G$ be a finite group and let $\tau$ be an automorphism of $G$
satisfying $\tau^r=1$. Using the $\tau$-embedding
$G\rtimes_\tau C_r\hookrightarrow G\wr C_r$, we define generalized
Frobenius--Schur indicators associated with the powers of a cyclic
permutation and investigate the representation-theoretic meaning of
their values. The discrete Fourier transform of these twisted
indicators gives the multiplicities of the irreducible constituents
of a cyclic tensor representation upon restriction to
$G\rtimes_\tau C_r$.

We then study twists by linear characters when $G$ is abelian.
Suppose that $G$ is the additive group of a vector space $V$ over a
finite field $k$ and that $\tau$ is induced by a linear map $A$.
The indicator $\nu_A^\mu$ associated with a generator of $C_r$ is
the indicator function of the solution set of the dual norm equation
$N_A^*\lambda=\mu$. For $A^*$-invariant $\mu$, this function is not
identically zero if and only if $[\mu]$ vanishes in
$\widehat H^0(C_r,V^*)$. When $r=p=\operatorname{char}k$,
nonvanishing for every invariant twist characterizes projectivity
of $V$ as a $k[C_p]$-module.

Finally, for finite abelian $G$, we express the spherical functions
of the associated Gelfand triple as orbit averages of characters.
The sum of the indicators associated with a cyclic generator,
taken over the irreducible characters of $G$, counts the
one-dimensional constituents of the induced representation.
When $r$ is prime, this count also determines the dimension of the
Hecke algebra.
\end{abstract}

\tableofcontents

%%%%%%%%%%%%%%%%%%%%%%%%%%%%%%%%%%%%%%%%%%%%%%%%%%%%%%%%%%%%
\section*{Introduction}
\phantomsection
\addcontentsline{toc}{section}{Introduction}
%%%%%%%%%%%%%%%%%%%%%%%%%%%%%%%%%%%%%%%%%%%%%%%%%%%%%%%%%%%%

Let $U$ be an irreducible complex representation of a finite group
$G$, with character $\chi$. Its classical Frobenius--Schur indicator
is defined by
\[
\nu_2(\chi)=\frac{1}{|G|}\sum_{g\in G}\chi(g^2).
\]
By the theorem of Frobenius and Schur \cite{FS}, this indicator takes
one of the values $1,-1,0$. It is zero if $U$ is not self-dual.
If $U$ is self-dual, it is $1$ or $-1$ according as a nondegenerate
$G$-invariant bilinear form on $U$ is symmetric or alternating.
Thus the character sum detects not only the existence of an
invariant form but also its symmetry. The question we consider
here is what representation-theoretic information can be read from
the sum after twisting it by an automorphism and a linear character.

Consider first a twist by an automorphism. For an automorphism
$\tau$ of $G$ satisfying $\tau^2=1$, Kawanaka and Matsuyama
\cite{KM} studied the indicator obtained by replacing $g^2$
with $g\tau(g)$. Its values on irreducible characters are again
$0,\pm1$, but ordinary self-duality is replaced by the condition
$\chi\circ\tau=\overline{\chi}$. Bump and Ginzburg \cite{BG}
studied higher Frobenius--Schur numbers using products of the form
\[
N_\tau(g)=g\,\tau(g)\cdots\tau^{r-1}(g),
\qquad \tau^r=1.
\]
Ceccherini-Silberstein, Scarabotti, and Tolli \cite{CST-Mackey}
treated twisted Frobenius--Schur theorems and criteria for
Gelfand pairs from the perspective of Mackey's theory of
representations associated with involutive anti-automorphisms.
When $\tau^2=1$, the corresponding anti-automorphism is
$g\mapsto\tau(g^{-1})$.

A second kind of twist weights the sum by a linear character $\xi$.
Its meaning is already apparent when $\tau=1$. Let $\C_\xi$ denote
the one-dimensional representation with character $\xi$. Then
\[
\begin{aligned}
\frac{1}{|G|}\sum_{g\in G}\chi(g^2)\overline{\xi(g)}
&=
\dim\Hom_G(\C_\xi,\operatorname{Sym}^2 U)\\
&\quad -
\dim\Hom_G(\C_\xi,\textstyle\bigwedge^2 U).
\end{aligned}
\]
Whereas the classical indicator detects the trivial representation
in $U\otimes U$, the weighted indicator detects $\C_\xi$ and
distinguishes whether it occurs in the symmetric or alternating
square. Marin \cite{Marin} explicitly used this weighted indicator
and its interpretation in his study of the Lie algebra structure
of a group algebra.

The same distinction appears in the description of spherical
functions. In \cite{Mizukawa}, the author extended the triple
$(S_{2n},H_n,\phi)$, formed from the symmetric and hyperoctahedral
groups, to wreath products and determined the irreducible
decompositions of the corresponding induced representations and
their spherical functions. The conditions on the partitions
indexing the irreducible constituents depend on whether the
weighted indicator takes the value $1$, $-1$, or $0$. Under the
characteristic map, factors of zonal polynomial type, Schur
$Q$-functions, or Schur functions occur according to the value
of the indicator and the choice of linear character of $H_n$.
Here we replace interchange of two tensor factors by cyclic
permutation of $r$ factors and examine the resulting relation
between indicator values and multiplicities.

In joint work with Shigeo Koshitani, reported in
\cite[Proposition~2.1 and Theorems~2.2--2.3]{MizukawaRIMS},
the author used a $\tau$-embedding to obtain a Fourier formula
relating restriction multiplicities of cyclic tensor
representations to generalized Frobenius--Schur indicators.
That formula is the starting point of the present paper.
Let $C_r=\langle a\rangle$ be the cyclic group of order $r$, and set
\[
W=G\wr C_r=G^r\rtimes C_r,
\qquad G_\tau(r)=G\rtimes_\tau C_r.
\]
The embedding is
\[
\iota:G_\tau(r)\hookrightarrow W,\qquad
(g,a^j)\longmapsto
\bigl(g,\tau(g),\ldots,\tau^{r-1}(g);a^j\bigr).
\]
Write $K$ for its image. This embedding allows the automorphism
$\tau$ of $G$ and cyclic permutation of the tensor factors to be
treated in a single representation. If a cyclic tensor
representation constructed from a representation $\rho$ of $G$
is restricted to $K$, its restriction multiplicities are given by
the discrete Fourier transform of the indicators associated with
the powers $a^j$ \cite[Theorems~2.2 and 2.3]{MizukawaRIMS}.
In particular, extend a linear character $\xi$ satisfying
$\xi\circ\tau=\xi$ by letting it act trivially on $C_r$.
With our convention for cyclic permutation, the indicator
associated with the generator $a$ is
\[
\nu_1^\xi(\chi)
=
\frac{1}{|G|}\sum_{g\in G}
\chi\bigl(N_\tau(g)\bigr)\overline{\xi(g)}.
\]
Here the subscript $1$ refers to the exponent $j=1$ in $a^j$.

We study this ndicator in two settings. First, suppose that $G$
is the additive group of a vector space $V$ over a finite field $k$
and that $\tau$ is given by $A\in\operatorname{GL}_k(V)$.
Parametrize the additive characters by elements of $V^*$, and
write $\lambda$ for the parameter of the representation and $\mu$
for that of the twist. For the norm operator
\[
N_A=I+A+\cdots+A^{r-1},
\]
the indicator $\nu_A^\mu(\lambda)$ is $1$ if
$N_A^*\lambda=\mu$ and $0$ otherwise. Consequently, if $A^*\mu=\mu$,
then $\nu_A^\mu$ is not identically zero if and only if the class
of $\mu$ vanishes in
\[
\widehat H^0(C_r,V^*)=(V^*)^{A^*}/N_A^*V^*.
\]
In particular, when $r=p=\operatorname{char}k$, applying this criterion to the indecomposable summands of $V$ gives
\[
\begin{aligned}
&\nu_A^\mu\not\equiv0
  \quad\text{for every }\mu\in(V^*)^{A^*}\\
&\hspace{28mm}\Longleftrightarrow\quad
  V\text{ is projective as a }k[C_p]\text{-module}.
\end{aligned}
\]
Thus an individual indicator value detects a solution of a linear
equation, whereas varying the invariant twist detects projectivity
of the module.

Second, suppose that $G$ is finite abelian. We consider the
representation induced from the linear character $\Xi$ of $K$
obtained by extending $\xi$ trivially on $C_r$. Frobenius
reciprocity connects this question with the restriction problem:
the restriction multiplicities computed above are also
multiplicities in $\operatorname{Ind}_K^W\Xi$ for the corresponding
irreducible representations of $W$. For homogeneous spaces of
semidirect products with an abelian normal subgroup,
Ceccherini-Silberstein, Scarabotti, and Tolli
\cite{CST-Semidirect} studied the decomposition of permutation
representations, multiplicity-freeness, and spherical functions.
Here we induce from $\Xi$ and compare two bases of the resulting
Hecke algebra: the primitive idempotent basis and the basis
arising from double cosets compatible with $\Xi$.

The spherical functions are given by character averages over
$C_r$-orbits in $\widehat{G^r}$. The indicator $\nu_1^\xi$
detects the constituents corresponding to singleton orbits.
Consequently,
\[
F_\xi=\sum_{\chi\in\widehat G}\nu_1^\xi(\chi)
\]
is the number of one-dimensional irreducible constituents of
$\operatorname{Ind}_K^W\Xi$. This interpretation holds for
arbitrary $r$. If $r=p$ is prime, all remaining orbits have
length $p$, and hence
\[
\dim_{\C}\mathcal H_\Xi(W,K)
=
\frac{|G|^{p-1}+(p-1)F_\xi}{p}.
\]
Thus, for a fixed twist, summing the indicators counts the
one-dimensional spherical constituents and, in prime order,
determines the dimension of the Hecke algebra.

Section~\ref{sec:cyclic-tensor} introduces the $\tau$-embedding
and cyclic tensor representations, derives the Fourier formula
for restriction multiplicities, and treats the case $r=2$.
Section~\ref{sec:linear-model} evaluates the indicator for additive
groups using the cyclic norm, Tate cohomology, and the
indecomposable decomposition in characteristic $p$. For background
on modular representation theory and group cohomology, see
\cite{Benson}. Section~\ref{sec:abelian-gelfand} describes the
Gelfand triple and its spherical functions for finite abelian $G$
and compares the counting formulas obtained from the two bases
of the Hecke algebra. We conclude with the example
$V=M_3\oplus M_2$, in which the vanishing of a twisted indicator
can be seen explicitly in the decomposition of the induced
representation.

%%%%%%%%%%%%%%%%%%%%%%%%%%%%%%%%%%%%%%%%%%%%%%%%%%%%%%%%%%%%
\section{The \texorpdfstring{$\tau$}{tau}-embedding and
generalized Frobenius--Schur indicators}
\label{sec:cyclic-tensor}
%%%%%%%%%%%%%%%%%%%%%%%%%%%%%%%%%%%%%%%%%%%%%%%%%%%%%%%%%%%%

\subsection{The twisted diagonal embedding}

Let 
$G$ be a finite group and let $\tau$ be an automorphism of $G$ satisfying
$\tau^r=1$. The order of $\tau$ may be a proper divisor of $r$.
Let
\[
C_r=\langle a\mid a^r=1\rangle.
\]
Form the semidirect product $G_\tau(r)=G\rtimes_\tau C_r$
with multiplication
\[
(g,a^i)(h,a^j)=\bigl(g\tau^i(h),a^{i+j}\bigr).
\]
Let $a$ act on $G^r$ by
\[
a\cdot(g_0,g_1,\ldots,g_{r-1})
=(g_1,g_2,\ldots,g_{r-1},g_0).
\]
The wreath product for this action is
$G\wr C_r=G^r\rtimes C_r$.

\begin{proposition}[$\tau$-embedding]
The map $\iota:G_\tau(r)\longrightarrow G\wr C_r$ defined by
\[
\iota(g,a^j)
=
\bigl(g,\tau(g),\tau^2(g),\ldots,\tau^{r-1}(g);a^j\bigr)
\]
is an injective homomorphism.
\end{proposition}

\begin{proof}
Since $\tau^r=1$,
\[
a^i\cdot\bigl(h,\tau(h),\ldots,\tau^{r-1}(h)\bigr)
=
\bigl(\tau^i(h),\tau^{i+1}(h),\ldots,\tau^{i+r-1}(h)\bigr).
\]
It follows that
\begin{align*}
\iota(g,a^i)\iota(h,a^j)
&=
\bigl(g\tau^i(h),\tau(g)\tau^{i+1}(h),\ldots,
 \tau^{r-1}(g)\tau^{i+r-1}(h);a^{i+j}\bigr)\\
&=\iota\bigl(g\tau^i(h),a^{i+j}\bigr).
\end{align*}
The first coordinate and the $C_r$-component determine $g$ and $a^j$,
respectively, so $\iota$ is injective.
\end{proof}

\subsection{Cyclic tensor representations}

To study finite harmonic analysis for the pair defined by the
$\tau$-embedding, we first specify the representations involved.
Let $(\rho,V_\rho)$ be a finite-dimensional complex representation
of $G$, not necessarily irreducible. Fix
$\zeta_r=\exp(2\pi i/r)$. For $0\leq k<r$, let $\varphi_k$ be the
one-dimensional representation of $C_r$ on $\C e_k$ given by
\[
\varphi_k(a)e_k=\zeta_r^k e_k.
\]
Define the cyclic shift $R$ on $V_\rho^{\otimes r}$ by
\[
R(v_0\otimes v_1\otimes\cdots\otimes v_{r-1})
=
v_1\otimes v_2\otimes\cdots\otimes v_{r-1}\otimes v_0.
\]

\begin{definition}
On $V_\rho(r,k)=V_\rho^{\otimes r}\otimes\C e_k$, define the
representation $R_{\rho,k}$ of $G\wr C_r$ by
\[
R_{\rho,k}(g_0,\ldots,g_{r-1};a^j)
=
\bigl((\rho(g_0)\otimes\cdots\otimes\rho(g_{r-1}))R^j\bigr)
\otimes\varphi_k(a^j).
\]
\end{definition}
In particular, for $j=1$ the action is
\begin{align*}
&R_{\rho,k}(g_0,\ldots,g_{r-1};a)
 (v_0\otimes\cdots\otimes v_{r-1}\otimes e_k)\\
&\qquad=
\zeta_r^k\bigl(\rho(g_0)v_1\otimes\rho(g_1)v_2\otimes\cdots
\otimes\rho(g_{r-2})v_{r-1}\otimes\rho(g_{r-1})v_0\bigr)
\otimes e_k.
\end{align*}
We shall restrict this representation to $G_\tau(r)$ via $\iota$.
\subsection{A trace formula for cyclic permutations}
For $0\leq j<r$, set
\[
d_j=\gcd(r,j),\qquad q_j=\frac{r}{d_j},
\]
with $\gcd(r,0)=r$. The permutation $s\mapsto s+j$ of
$\mathbb Z/r\mathbb Z$ has $d_j$ cycles, each of length $q_j$.
The corresponding trace formula is as follows.

\begin{lemma}[Cycle trace formula]
\label{lem:cycle-trace}
For $T_0,\ldots,T_{r-1}\in\End(V_\rho)$,
\[
\Tr\bigl((T_0\otimes\cdots\otimes T_{r-1})R^j\bigr)
=
\prod_{\ell=0}^{d_j-1}
\Tr\bigl(T_\ell T_{\ell+j}\cdots T_{\ell+(q_j-1)j}\bigr),
\]
where the indices are taken modulo $r$.
\end{lemma}
Applying the lemma to $R_{\rho,k}$ gives the following formula.
\begin{proposition}
Let $\bm g=(g_0,\ldots,g_{r-1})\in G^r$, and write
$\chi_{\rho,k}=\Tr R_{\rho,k}$. Then
\begin{equation}
\chi_{\rho,k}(\bm g;a^j)
=
\zeta_r^{jk}
\prod_{\ell=0}^{d_j-1}
\chi_\rho\bigl(g_\ell g_{\ell+j}\cdots
                    g_{\ell+(q_j-1)j}\bigr),
\label{eq:wreath-character}
\end{equation}
with indices taken modulo $r$.
\end{proposition}

\subsection{Restriction to \texorpdfstring{$G_\tau(r)$}{the subgroup}}

On the image of $\iota$, the coordinates of $\bm g$ are
$g_s=\tau^s(g)$. Thus
\[
g_\ell g_{\ell+j}\cdots g_{\ell+(q_j-1)j}
=
\tau^\ell\bigl(g\,\tau^j(g)\tau^{2j}(g)
                  \cdots\tau^{(q_j-1)j}(g)\bigr).
\]
This suggests the following partial twisted norm.

\begin{definition}
For $0\leq j<r$, set
\[
N_{\tau,j}(g)
=
g\,\tau^j(g)\tau^{2j}(g)\cdots\tau^{(q_j-1)j}(g),
\qquad q_j=\frac{r}{\gcd(r,j)}.
\]
\end{definition}

Equation~\eqref{eq:wreath-character} now takes the following form.

\begin{theorem}[Restricted character formula]
\begin{equation}
\chi_{\rho,k}\bigl(\iota(g,a^j)\bigr)
=
\zeta_r^{jk}
\prod_{\ell=0}^{d_j-1}
\chi_\rho\bigl(\tau^\ell(N_{\tau,j}(g))\bigr).
\label{eq:restricted-character}
\end{equation}
\end{theorem}
We record two special cases. For $j=0$, we have $d_0=r$ and $q_0=1$,
so
\[
\chi_{\rho,k}\bigl(\iota(g,1)\bigr)
=
\prod_{\ell=0}^{r-1}\chi_\rho(\tau^\ell(g)).
\]
For $j=1$, we have $d_1=1$ and $q_1=r$. In this case,
\[
N_{\tau,1}(g)=g\tau(g)\cdots\tau^{r-1}(g)=N_\tau(g),
\]
and consequently
\[
\chi_{\rho,k}\bigl(\iota(g,a)\bigr)
=
\zeta_r^k\chi_\rho(N_\tau(g)).
\]

\subsection{Generalized Frobenius--Schur indicators}

Let $\vartheta$ be an irreducible representation of $G_\tau(r)$,
and use the same symbol for its character. Its multiplicity in the
restriction of $R_{\rho,k}$ is
\[
m(\rho,k,\vartheta)
=
\bigl\langle\chi_{\rho,k}|_{G_\tau(r)},\vartheta
\bigr\rangle_{G_\tau(r)},
\]
where, for functions $f,h$ on a finite group $H$, we use
\[
\langle f,h\rangle_H
=
\frac1{|H|}\sum_{x\in H}f(x)\overline{h(x)}.
\]

\begin{definition}[Generalized Frobenius--Schur indicator]
For $0\leq j<r$, define
\begin{equation}
\nu_j^\vartheta(\chi_\rho)
=
\frac1{|G|}\sum_{g\in G}
\left(\prod_{\ell=0}^{d_j-1}
\chi_\rho\bigl(\tau^\ell(N_{\tau,j}(g))\bigr)\right)
\overline{\vartheta(g,a^j)}.
\label{eq:general-indicator}
\end{equation}
\end{definition}

The restriction multiplicities are the discrete Fourier transform
of these indicators.

\begin{theorem}[Fourier formula]
\begin{equation}
m(\rho,k,\vartheta)
=
\frac1r\sum_{j=0}^{r-1}
\nu_j^\vartheta(\chi_\rho)\zeta_r^{jk}.
\label{eq:fourier-forward}
\end{equation}
\end{theorem}

\begin{proof}
By the character inner product and
\eqref{eq:restricted-character},
\begin{align*}
m(\rho,k,\vartheta)
&=
\frac1{r|G|}
\sum_{j=0}^{r-1}\sum_{g\in G}
\chi_{\rho,k}\bigl(\iota(g,a^j)\bigr)
\overline{\vartheta(g,a^j)}\\
&=
\frac1r\sum_{j=0}^{r-1}
\zeta_r^{jk}\nu_j^\vartheta(\chi_\rho).
\end{align*}
\end{proof}

Fourier inversion gives the converse formula.

\begin{theorem}[Fourier inversion]
\begin{equation}
\nu_j^\vartheta(\chi_\rho)
=
\sum_{k=0}^{r-1}m(\rho,k,\vartheta)\zeta_r^{-jk}.
\label{eq:fourier-inverse}
\end{equation}
In particular,
\[
\nu_j^\vartheta(\chi_\rho)\in\mathbb Z_{\geq0}[\zeta_r].
\]
\end{theorem}

Thus the generalized Frobenius--Schur indicators have a
representation-theoretic interpretation as Fourier coefficients
arising from the cyclic tensor representations.

\subsection{Twisting by a linear character}

Let $\xi:G\longrightarrow\C^\times$ be a linear character satisfying
\begin{equation}
\xi\circ\tau=\xi.
\label{tauinv}
\end{equation}
Then $\Xi(g,a^j)=\xi(g)$ defines a linear character of $G_\tau(r)$
extending $\xi$. Throughout, we use this extension, which is trivial
on $C_r$. When the extension is understood, we write $\xi$ in place
of $\Xi$ in the superscript of the indicator and in the
multiplicity. %文脈が明らかな場合は\Xiを\xiと書く
The full-cycle indicator, corresponding to $j=1$,
is
\begin{equation}
\nu_1^\xi(\chi_\rho)
=
\frac1{|G|}\sum_{g\in G}
\chi_\rho(N_\tau(g))\overline{\xi(g)}.
\label{eq:xi-full-cycle}
\end{equation}
It is a character-weighted average along the twisted norm map.

\subsection{The case \texorpdfstring{$r=2$}{r = 2} and
Frobenius--Schur type formulas}

For $r=2$, the general construction gives a family of formulas
containing the classical Frobenius--Schur theorem. For an
automorphism $\tau$ of $G$, write
\[
{}^\tau\chi(g)=\chi(\tau(g)).
\]

\begin{theorem}[Twisted Frobenius--Schur theorem]
Suppose that $r=2$. For $\chi_\rho\in\Irr(G)$,
\[
\frac1{|G|}\sum_{g\in G}
\chi_\rho(g\tau(g))\overline{\xi(g)}\in\{1,-1,0\}.
\]
More precisely, the sum is zero if
$\chi_\rho\neq\xi\,{}^\tau\overline{\chi_\rho}$.
If $\chi_\rho=\xi\,{}^\tau\overline{\chi_\rho}$, then
\[
\frac1{|G|}\sum_{g\in G}
\chi_\rho(g\tau(g))\overline{\xi(g)}
=
\begin{cases}
 1,&m(\rho,0,\xi)=1,\\
-1,&m(\rho,1,\xi)=1.
\end{cases}
\]
\end{theorem}

\begin{proof}
There are two indicators, corresponding to $j=0$ and $j=1$:
\[
\nu_0^\xi(\chi_\rho)
=
\frac1{|G|}\sum_{g\in G}
\chi_\rho(g)\chi_\rho(\tau(g))\overline{\xi(g)},
\qquad
\nu_1^\xi(\chi_\rho)
=
\frac1{|G|}\sum_{g\in G}
\chi_\rho(g\tau(g))\overline{\xi(g)}.
\]
The Fourier formula gives
\begin{align*}
m(\rho,0,\xi)
&=\tfrac12\bigl(\nu_0^\xi(\chi_\rho)+\nu_1^\xi(\chi_\rho)\bigr),\\
m(\rho,1,\xi)
&=\tfrac12\bigl(\nu_0^\xi(\chi_\rho)-\nu_1^\xi(\chi_\rho)\bigr).
\end{align*}
Conversely,
\begin{align}
\nu_0^\xi(\chi_\rho)
 &=m(\rho,0,\xi)+m(\rho,1,\xi),\label{000}\\
\nu_1^\xi(\chi_\rho)
 &=m(\rho,0,\xi)-m(\rho,1,\xi).\label{111}
\end{align}
Since $\chi_\rho$ is irreducible,
\[
\nu_0^\xi(\chi_\rho)
=
\bigl\langle\chi_\rho,\xi\,{}^\tau\overline{\chi_\rho}
\bigr\rangle_G
=
\begin{cases}
1,&\chi_\rho=\xi\,{}^\tau\overline{\chi_\rho},\\
0,&\chi_\rho\neq\xi\,{}^\tau\overline{\chi_\rho}.
\end{cases}
\]
The assertions now follow from \eqref{000} and \eqref{111}, since
the two multiplicities are nonnegative integers.
\end{proof}

%%%%%%%%%%%%%%%%%%%%%%%%%%%%%%%%%%%%%%%%%%%%%%%%%%%%%%%%%%%%
\section{Linear algebra models}
\label{sec:linear-model}
%%%%%%%%%%%%%%%%%%%%%%%%%%%%%%%%%%%%%%%%%%%%%%%%%%%%%%%%%%%%

\subsection{The additive group of a vector space}

We first examine the indicator in a linear algebra model.
Let $p$ be prime, let $q=p^f$, and let $V$ be an $n$-dimensional
vector space over $\F_q$. Regard $V$ as an additive group.
Since $\operatorname{GL}_{\F_q}(V)\simeq\operatorname{GL}_n(\F_q)$
is finite, every $A\in\operatorname{GL}_{\F_q}(V)$ satisfies
$A^r=I$ for some positive integer $r$. Fix such a pair $(A,r)$
and set $\tau(v)=Av$. The twisted norm becomes the $\F_q$-linear map
\[
N_A=I+A+A^2+\cdots+A^{r-1}:V\longrightarrow V.
\]

Let $\psi_0$ be the additive character of the prime field given by
\[
\psi_0:\F_p\longrightarrow\C^\times,\qquad
\psi_0(\overline m)=\exp(2\pi \sqrt{-1} m/p)\quad(m\in\mathbb Z),
\]
and set
\[
\psi_q=\psi_0\circ\Tr_{\F_q/\F_p}.
\]
This is a nontrivial additive character of $\F_q$. For
$\lambda\in V^*=\Hom_{\F_q}(V,\F_q)$, put
\[
\chi_\lambda(v)=\psi_q(\lambda(v)).
\]
Then $V^*\longrightarrow\widehat V$, $\lambda\longmapsto\chi_\lambda$,
is an isomorphism of abelian groups.
For $\mu\in V^*$, define \[\xi_\mu(v)=\psi_q(\mu(v)).\]
This character plays the role of $\xi$ in \eqref{tauinv}.
Let $A^*:V^*\longrightarrow V^*$ denote the dual map
$A^*\lambda=\lambda\circ A$.\footnote{We let the generator $a$ act
on $V^*$ as $A^*$. With the usual contragredient action
$(A^{-1})^*$, both the invariant subspace and the image of the
norm are unchanged. The description of degree-zero Tate
cohomology below is therefore the same for either convention.}
Then
\[
\chi_\lambda(Av)
=\psi_q(\lambda(Av))
=\psi_q((A^*\lambda)(v))
=\chi_{A^*\lambda}(v).
\]
Thus $\xi_\mu(Av)=\xi_{A^*\mu}(v)$. Since $V^*\to\widehat V$ is
injective, $\xi_\mu$ is $A$-invariant if and only if
\begin{equation}
A^*\mu=\mu.
\label{eq:A-invariant-mu}
\end{equation}
This is the condition for $\xi_\mu$ to extend to a linear character
of $V\rtimes_A C_r$. When it holds, we use the extension
\[
\Xi_\mu(v,a^j)=\xi_\mu(v).
\]
The quantity $\nu_A^\mu(\lambda)$ below is then the full-cycle
indicator $\nu_1^{\Xi_\mu}(\chi_\lambda)$. Its defining sum,
however, makes sense for every $\mu\in V^*$, without assuming
$A$-invariance. Set
\begin{equation}
\nu_A^\mu(\lambda)
=
\frac1{|V|}\sum_{v\in V}
\chi_\lambda(N_Av)\overline{\xi_\mu(v)}.
\label{eq:linear-indicator}
\end{equation}
Since $\overline{\xi_\mu(v)}=\psi_q(-\mu(v))$, we have
\begin{align*}
\nu_A^\mu(\lambda)
&=\frac1{|V|}\sum_{v\in V}
   \psi_q\bigl(\lambda(N_Av)-\mu(v)\bigr)\\
&=\frac1{|V|}\sum_{v\in V}
   \psi_q\bigl((N_A^*\lambda-\mu)(v)\bigr),
\end{align*}
where
\[
N_A^*=I+A^*+(A^*)^2+\cdots+(A^*)^{r-1}.
\]
Orthogonality of additive characters gives the following result.

\begin{theorem}[Affine norm-fiber theorem]
\label{th:ant}
For all $\lambda,\mu\in V^*$,
\[
\nu_A^\mu(\lambda)
=
\begin{cases}
1,&N_A^*\lambda=\mu,\\
0,&N_A^*\lambda\neq\mu.
\end{cases}
\]
Thus the support of $\nu_A^\mu$, as a function of $\lambda$, is
\[
\Supp(\nu_A^\mu)=(N_A^*)^{-1}(\mu)
=\{\lambda\in V^*:N_A^*\lambda=\mu\}.
\]
\end{theorem}

\begin{remark}
Dualizing $N_A(A-I)=A^r-I=0$ gives $(A^*-I)N_A^*=0$. Hence
\[
\Img N_A^*\subseteq \ker(A^*-I)=(V^*)^{A^*}.
\]
If $\nu_A^\mu(\lambda)\neq0$ for some $\lambda$, then
$\mu=N_A^*\lambda$ belongs to $(V^*)^{A^*}$, so $\xi_\mu$ is
$A$-invariant. In particular, if $\xi_\mu$ is not $A$-invariant,
then $\nu_A^\mu(\lambda)=0$ for every $\lambda\in V^*$.
\end{remark}

\begin{corollary}
The support of $\nu_A^\mu$ is either empty or a translate of
$\ker N_A^*$. More precisely, it is nonempty if and only if
$\mu\in\Img N_A^*$. If $N_A^*\lambda_0=\mu$, then
\[
\Supp(\nu_A^\mu)=\lambda_0+\ker N_A^*.
\]
Thus, when nonempty, the support is a coset of $\ker N_A^*$ and
hence an affine subspace of $V^*$.
\end{corollary}

In the untwisted case, $\Supp(\nu_A^0)=\ker N_A^*$ is a linear
subspace. A twist by $\xi_\mu$ specifies a translate of this
subspace whenever the fiber is nonempty. In this model, the
generalized Frobenius--Schur indicator $\nu_A^\mu$ is precisely the
indicator function of the fiber $(N_A^*)^{-1}(\mu)$ of the dual
norm map.

\subsection{Tate cohomology and the obstruction to a nonempty norm fiber}
\label{subsec:tate-obstruction}

The indicator carries information not only about the characters
of $G$, but also about the module structure for the cyclic group
acting through $\tau$. In the linear model,
Theorem~\ref{th:ant} identifies nonempty support with membership
of $\mu$ in $\Img N_A^*$. We now interpret this condition in terms
of Tate cohomology.

Let $C_r=\langle a\mid a^r=1\rangle$ act on $V^*$ by
$a\cdot\lambda=A^*\lambda$. Since
\[
(A^*-I)N_A^*=N_A^*(A^*-I)=0,
\]
we have $\Img N_A^*\subseteq(V^*)^{A^*}$. By the standard
description of degree-zero Tate cohomology
\cite[Vol.~II, \S5.15]{Benson},
\[
\widehat H^0(C_r,V^*)=\frac{(V^*)^{A^*}}{N_A^*V^*}.
\]

\begin{theorem}[A Tate-cohomological criterion for nonvanishing]
\label{tatevan}
Let $\mu\in(V^*)^{A^*}$. The following are equivalent:
\begin{enumerate}
\item There exists $\lambda\in V^*$ such that $\nu_A^\mu(\lambda)\neq0$.
\item $[\mu]=0$ in $\widehat H^0(C_r,V^*)$.
\end{enumerate}
\end{theorem}

\begin{proof}
The class $[\mu]$ vanishes if and only if $\mu\in N_A^*V^*$.
By Theorem~\ref{th:ant}, this is equivalent to the existence of
$\lambda\in V^*$ with $\nu_A^\mu(\lambda)\neq0$.
\end{proof}

Thus $[\mu]$ is the obstruction to nonempty support for the
$\xi_\mu$-twisted indicator. If $[\mu]=0$ and $N_A^*\lambda_0=\mu$,
then
\[
\Supp(\nu_A^\mu)=(N_A^*)^{-1}(\mu)=\lambda_0+\ker N_A^*.
\]
Degree-zero Tate cohomology therefore measures the obstruction to
existence, whereas $\ker N_A^*$ is the direction space of a
nonempty fiber.

\subsection{The semisimple and modular cases}

Suppose first that $p\nmid r$. Since $A^r=I$, we have
$(N_A^*)^2=rN_A^*$; moreover, $N_A^*\mu=r\mu$ for
$\mu\in(V^*)^{A^*}$. Hence
\[
P=\frac1rN_A^*
\]
is a projection onto $(V^*)^{A^*}$. This is the action on $V^*$
of the central idempotent
\[
e_{\mathrm{triv}}=\frac1r\sum_{j=0}^{r-1}a^j
\]
in $\F_q[C_r]$. In particular,
\[
N_A^*V^*=(V^*)^{A^*},
\qquad
\widehat H^0(C_r,V^*)=0.
\]
By Theorem~\ref{tatevan}, $\nu_A^\mu$ is therefore not identically
zero for any invariant $\mu$. Indeed, $\lambda=r^{-1}\mu$ gives
$N_A^*\lambda=\mu$.

When $p\mid r$, this normalization is unavailable, and the
inclusion $N_A^*V^*\subseteq(V^*)^{A^*}$ can be strict.
An $A^*$-invariant element need not be of the form $N_A^*\lambda$.
The quotient
\[
\widehat H^0(C_r,V^*)=(V^*)^{A^*}/N_A^*V^*
\]
records the difference between the invariant subspace and the
image of the norm, and hence determines nonvanishing as in
Theorem~\ref{tatevan}.

We now specialize to $r=p$. Thus $A^p=I$ and
$N_A=I+A+\cdots+A^{p-1}$. Set $J=A-I$. In characteristic $p$,
\[
J^p=(A-I)^p=A^p-I=0.
\]

\begin{proposition}
In characteristic $p$, with $r=p$, we have
\[
N_A=I+A+\cdots+A^{p-1}=J^{p-1}.
\]
\end{proposition}

\begin{proof}
In $\F_q[X]$,
\[
(1-(1+X))\sum_{i=0}^{p-1}(1+X)^i
=1-(1+X)^p=-X^p.
\]
Since $\F_q[X]$ is an integral domain, canceling $-X$ gives
\[
\sum_{i=0}^{p-1}(1+X)^i=X^{p-1}.
\]
Substituting $X=J=A-I$ yields the result.
\end{proof}

\subsection{Indecomposable modules for the cyclic group of order
\texorpdfstring{$p$}{p}}
\label{subsec:cp-indecomposable}

Continue to write $k=\F_q$, where $\operatorname{char}k=p$, and
take $r=p$. The generator $a$ of $C_p$ acts on $V$ as $A$, with
\[
J=A-I,\qquad J^p=0,\qquad N_A=J^{p-1}.
\]
To determine the action of the norm, we recall the indecomposable
decomposition of a $k[C_p]$-module.
We have $k[C_p]\simeq k[X]/(X^p-1)$. Since $X^p-1=(X-1)^p$ in
characteristic $p$, setting $t=X-1$ gives
\begin{equation}
k[C_p]\simeq k[t]/(t^p).
\label{eq:cp-group-algebra}
\end{equation}
Under this isomorphism, $a$ corresponds to $1+t$ and $a-1$ to $t$.
Thus $t$ acts on $V$ by $t\cdot v=Jv$.

For $1\leq s\leq p$, set
\begin{equation}
M_s=k[t]/(t^s).
\label{eq:cp-module-Ms}
\end{equation}
Since $t^p=0$ on $M_s$, it is naturally a $k[C_p]$-module, with
\[
a\cdot f(t)=(1+t)f(t)\pmod{t^s}.
\]
Choose the basis
\[
e_1=t^{s-1},\quad e_2=t^{s-2},\quad\ldots,\quad e_s=1,
\]
using the same notation for a polynomial and its residue class.
If $J_s$ denotes the action of $t$ on $M_s$, then
\[
J_se_1=0,\qquad J_se_i=e_{i-1}\quad(2\leq i\leq s).
\]
Thus $J_s$ is a nilpotent Jordan block of size $s$, and the
generator $a$ acts as $A_s=I+J_s$.

\begin{proposition}[Indecomposable modules for $C_p$]
\label{prop:cp-indecomposable}
Up to isomorphism, $M_1,\ldots,M_p$ are all the finite-dimensional
indecomposable $k[C_p]$-modules. For every finite-dimensional
$k[C_p]$-module $V$, there are unique nonnegative integers
$m_1,\ldots,m_p$ such that
\begin{equation}
V\simeq\bigoplus_{s=1}^{p}M_s^{\oplus m_s}.
\label{eq:cp-decomposition}
\end{equation}
\end{proposition}

\begin{proof}
First consider $M_s$. We have $\ker J_s=ke_1$, so its kernel has
dimension one. Suppose that $M_s=U\oplus W$ were a direct sum of
two nonzero submodules. The spaces $U$ and $W$ would be
$J_s$-stable, and both restrictions of $J_s$ would be nilpotent.
A nilpotent endomorphism of a nonzero finite-dimensional space
has nonzero kernel. Hence
\[
\ker J_s=\ker(J_s|_U)\oplus\ker(J_s|_W)
\]
would have dimension at least two, a contradiction. Thus $M_s$
is indecomposable.

Now let $V$ be an arbitrary finite-dimensional $k[C_p]$-module.
Write $A$ for the action of $a$ and put $J=A-I$. Since $J^p=0$,
the minimal polynomial of $J$ divides $X^p$ and hence splits over
$k$. Thus $J$ has a Jordan form over $k$; algebraic closure is not
required. Its blocks have size at most $p$. The subspace spanned
by each block is stable under $J$, and therefore under $A=I+J$.
The submodule corresponding to a block of size $s$ is isomorphic
to $M_s$. This proves \eqref{eq:cp-decomposition}.

If $V$ is indecomposable, its Jordan form can have only one block.
Thus the list $M_1,\ldots,M_p$ is exhaustive. The multiplicities
$m_s$ are unique by uniqueness of the numbers of Jordan blocks
of each size.
\end{proof}

\begin{remark}
The module $M_1$ is the one-dimensional trivial module.
For $s>1$, the nonzero proper submodule $tM_s$ shows that $M_s$
is not irreducible. Thus \eqref{eq:cp-decomposition} is a
decomposition into indecomposable modules, not into irreducible
modules.
\end{remark}

\begin{remark}
The module $M_p\simeq k[C_p]$ is free of rank one over the group
algebra and is therefore projective. For $s<p$, however, $M_s$
is not projective. Indeed, the natural surjection
$M_p\twoheadrightarrow M_s$ has nonzero kernel. If $M_s$ were
projective, the surjection would split, giving a nontrivial direct
sum decomposition of $M_p$, contrary to
Proposition~\ref{prop:cp-indecomposable}.
\end{remark}

\subsection{Norms and indicators on indecomposable modules}
\label{subsec:cp-block-indicator}

We compute the norm and the twisted indicator on each $M_s$.
As before, the generator acts on the dual space as $A_s^*$.
Let $e_1^*,\ldots,e_s^*$ be the basis dual to the Jordan basis
$e_1,\ldots,e_s$ of $M_s$. Then
\[
J_s^*e_i^*=e_{i+1}^*\quad(1\leq i<s),
\qquad J_s^*e_s^*=0.
\]

\begin{proposition}
\label{prop:cp-block-norm}
For $1\leq s\leq p$, we have $(M_s^*)^{A_s^*}=ke_s^*$.
If $\lambda=\sum_{i=1}^{s}\alpha_i e_i^*\in M_s^*$, then
\begin{equation}
N_{A_s}^*\lambda
=
\begin{cases}
0,&1\leq s<p,\\
\alpha_1e_p^*,&s=p.
\end{cases}
\label{eq:cp-block-dual-norm}
\end{equation}
Consequently,
\begin{equation}
\widehat H^0(C_p,M_s^*)
\simeq
\begin{cases}
k,&1\leq s<p,\\
0,&s=p.
\end{cases}
\label{eq:cp-block-tate}
\end{equation}
\end{proposition}

\begin{proof}
Since $A_s^*-I=J_s^*$, we have
$(M_s^*)^{A_s^*}=\ker J_s^*=ke_s^*$. The dual norm is
$N_{A_s}^*=(J_s^*)^{p-1}$. For $s<p$, the equality $(J_s^*)^s=0$
implies that $N_{A_s}^*=0$. For $s=p$,
\[
(J_p^*)^{p-1}e_1^*=e_p^*,\qquad
(J_p^*)^{p-1}e_i^*=0\quad(2\leq i\leq p),
\]
which proves \eqref{eq:cp-block-dual-norm}. If $s<p$, the Tate
cohomology group is $ke_s^*/\{0\}\simeq k$. If $s=p$, then
$N_{A_p}^*M_p^*=ke_p^*=(M_p^*)^{A_p^*}$, so it is zero.
\end{proof}

Every invariant twist on $M_s$ thus has parameter $\mu=be_s^*$
for some $b\in k$. The indicator is determined by
\eqref{eq:cp-block-dual-norm}.

\begin{theorem}[The twisted indicator on an indecomposable module]
\label{thm:cp-block-indicator}
Let $1\leq s\leq p$, and write
$\lambda=\sum_{i=1}^{s}\alpha_i e_i^*$ and $\mu=be_s^*$.
Then
\begin{equation}
\nu_{A_s}^{\,be_s^*}(\lambda)
=
\begin{cases}
\delta_{b,0},&1\leq s<p,\\
\delta_{\alpha_1,b},&s=p,
\end{cases}
\label{eq:cp-block-indicator}
\end{equation}
where $\delta_{x,y}$ is the Kronecker delta.
\end{theorem}

\begin{proof}
By Theorem~\ref{th:ant}, $\nu_{A_s}^\mu(\lambda)$ is nonzero
precisely when $N_{A_s}^*\lambda=\mu$, in which case its value
is $1$. Now apply \eqref{eq:cp-block-dual-norm}.
\end{proof}

On a block of size $s<p$, a nontrivial invariant twist makes the
indicator identically zero. On a block of size $p$, the indicator
is not identically zero for any invariant twist. Its value is
determined by the condition $\alpha_1=b$ on the coefficient of
$e_1^*$ in $\lambda$. The nonvanishing set is therefore an affine
hyperplane in $M_p^*\simeq k^p$, with $q^{p-1}$ points. We record
this count separately.

\begin{proposition}
For every $b\in k$,
$
\bigl|\Supp(\nu_{A_p}^{\,be_p^*})\bigr|=q^{p-1}.
$
\end{proposition}

\subsection{Evaluation on an arbitrary
\texorpdfstring{$C_p$}{cyclic group}-module}
\label{subsec:cp-general-indicator}

Fix a decomposition
\[
V\simeq\bigoplus_{s=1}^{p}M_s^{\oplus m_s}.
\]
Denote the basis of the $h$th copy of $M_s$ by
$e_{s,h,1},\ldots,e_{s,h,s}$, where $1\leq h\leq m_s$.
In the dual basis, write
\[
\lambda
=
\sum_{s=1}^{p}\sum_{h=1}^{m_s}\sum_{i=1}^{s}
\alpha_{s,h,i}e_{s,h,i}^*,
\qquad \alpha_{s,h,i}\in k.
\]
Every $A^*$-invariant $\mu$ has a unique expression %top terms in each copies
\[
\mu=
\sum_{s=1}^{p}\sum_{h=1}^{m_s}b_{s,h}e_{s,h,s}^*.
\]

\begin{theorem}[Evaluation from the indecomposable decomposition]
\label{thm:cp-general-indicator}
With the notation above,
\begin{equation}
\nu_A^\mu(\lambda)
=
\left(\prod_{s=1}^{p-1}\prod_{h=1}^{m_s}\delta_{b_{s,h},0}\right)
\left(\prod_{h=1}^{m_p}\delta_{\alpha_{p,h,1},b_{p,h}}\right),
\label{eq:cp-general-indicator}
\end{equation}
where an empty product is $1$. In particular, $\nu_A^\mu$ is
not identically zero if and only if
\begin{equation}
b_{s,h}=0
\qquad(1\leq s<p,\ 1\leq h\leq m_s).
\label{eq:cp-nonvanishing-condition}
\end{equation}
\end{theorem}

\begin{proof}
Since $A$ preserves the direct sum decomposition, $N_A$ and $N_A^*$
act block by block. Proposition~\ref{prop:cp-block-norm} gives
\[
N_A^*\lambda
=
\sum_{h=1}^{m_p}\alpha_{p,h,1}e_{p,h,p}^*.
\]
Thus $N_A^*\lambda=\mu$ if and only if
\eqref{eq:cp-nonvanishing-condition} holds and
$\alpha_{p,h,1}=b_{p,h}$ for every $1\leq h\leq m_p$.
Theorem~\ref{th:ant} now gives \eqref{eq:cp-general-indicator}.
When \eqref{eq:cp-nonvanishing-condition} holds, the specified
values of $\alpha_{p,h,1}$ can always be chosen, proving the last
assertion.
\end{proof}

\begin{corollary}
\label{cor:cp-tate-and-count}
Let $n=\dim_k V=\sum_{s=1}^{p}s\,m_s$. Then
\[
\operatorname{rank}N_A=m_p,\qquad
\dim_k\widehat H^0(C_p,V^*)=\sum_{s=1}^{p-1}m_s.
\]
For $\mu\in(V^*)^{A^*}$,
\[
\#\{\lambda\in V^*:\nu_A^\mu(\lambda)\neq0\}
=
\begin{cases}
q^{n-m_p},
 & b_{s,h}=0\quad(1\leq s<p,\ 1\leq h\leq m_s),\\
0,&\text{otherwise}.
\end{cases}
\]
\end{corollary}

\begin{proof}
The norm has rank one on each copy of $M_p$ and is zero on every
smaller block. Hence its rank on $V$ is $m_p$. Applying
Proposition~\ref{prop:cp-block-norm} to each summand gives the
dimension of the Tate cohomology group. When the nonvanishing
condition holds, Theorem~\ref{thm:cp-general-indicator} prescribes
exactly the $m_p$ coordinates $\alpha_{p,h,1}$ of $\lambda$ and
leaves the other $n-m_p$ coordinates free. There are therefore
$q^{n-m_p}$ choices.
\end{proof}

\begin{remark}
The coordinates $b_{s,h}$ depend on the choice of decomposition
and basis. Condition~\eqref{eq:cp-nonvanishing-condition} does not:
it is equivalent to $\mu\in N_A^*V^*$, or, by Theorem~\ref{tatevan},
to $[\mu]=0$ in $\widehat H^0(C_p,V^*)$.
\end{remark}

Thus the components of $\mu$ on blocks of size less than $p$
determine whether the indicator is identically zero. When these
components vanish, those on the blocks of size $p$ specify the
affine subspace on which the indicator is nonzero.

\begin{corollary}
\label{cor:cp-all-twists}
The following conditions on $V$ are equivalent:
\begin{enumerate}
\item $\nu_A^\mu\not\equiv0$ for every $\mu\in(V^*)^{A^*}$.
\item $m_s=0$ for all $1\leq s<p$.
\item $V$ is projective as a $k[C_p]$-module.
\end{enumerate}
\end{corollary}

\begin{proof}
The first two conditions are equivalent by
Theorem~\ref{thm:cp-general-indicator}. Indeed, if a block of size
less than $p$ occurs, choose an invariant $\mu$ with a nonzero
component on the invariant line of its dual block. Then
$\nu_A^\mu\equiv0$.

Under the second condition,
\[
V\simeq M_p^{\oplus m_p}\simeq k[C_p]^{\oplus m_p}
\]
is free over $k[C_p]$ and hence projective. Conversely, every
direct summand of a projective module is projective. Since
$M_s$ is not projective for $s<p$, no such summand can occur
in a projective $V$.
\end{proof}

\subsection{The example \texorpdfstring{$M_3\oplus M_2$}{M3 + M2}}
\label{subsec:cp-mixed-example}

Take $k=\F_3$ and $V=M_3\oplus M_2$. Let the generator act by
\[
A=A_3\oplus A_2,\qquad
A_3=
\begin{pmatrix}
1&1&0\\0&1&1\\0&0&1
\end{pmatrix},
\qquad
A_2=
\begin{pmatrix}
1&1\\0&1
\end{pmatrix}.
\]
Writing $v=(x_1,x_2,x_3;y_1,y_2)$, we obtain
\[
N_A=(A-I)^2=
\begin{pmatrix}
0&0&1&0&0\\
0&0&0&0&0\\
0&0&0&0&0\\
0&0&0&0&0\\
0&0&0&0&0
\end{pmatrix},
\qquad N_Av=(x_3,0,0;0,0).
\]
In dual coordinates
$\lambda=(\alpha_1,\alpha_2,\alpha_3;\beta_1,\beta_2)$, this gives
\[
N_A^*\lambda=(0,0,\alpha_1;0,0).
\]
The $A^*$-invariant elements, equivalently those fixed by the
transpose of $A$, are
\[
\mu=(0,0,b;0,c),\qquad b,c\in\F_3.
\]
Hence $N_A^*\lambda=\mu$ if and only if $\alpha_1=b$ and $c=0$.
In particular,
\begin{equation}
\nu_A^\mu(\lambda)
=
\begin{cases}
1,&\alpha_1=b\ \text{and}\ c=0,\\
0,&\text{otherwise}.
\end{cases}
\label{eq:cp-mixed-indicator}
\end{equation}

This value can also be checked directly. Put $\omega=\exp(2\pi i/3)$.
Then
\[
\chi_\lambda(N_Av)=\omega^{\alpha_1x_3},
\qquad
\overline{\xi_\mu(v)}=\omega^{-bx_3-cy_2}.
\]
It follows that
\begin{align*}
\nu_A^\mu(\lambda)
&=\frac1{3^5}
\sum_{x_1,x_2,x_3,y_1,y_2\in\F_3}
\omega^{(\alpha_1-b)x_3-cy_2}\\
&=
\left(\frac13\sum_{x_3\in\F_3}\omega^{(\alpha_1-b)x_3}\right)
\left(\frac13\sum_{y_2\in\F_3}\omega^{-cy_2}\right)
=\delta_{\alpha_1,b}\delta_{c,0},
\end{align*}
in agreement with \eqref{eq:cp-mixed-indicator}.

For $c=0$, the coordinates $\alpha_2,\alpha_3,\beta_1,\beta_2$
are free, so the indicator is nonzero at $3^4=81$ points.
For $c\neq0$, it vanishes for every $\lambda$.

Writing the dual basis as $e_1^*,e_2^*,e_3^*;f_1^*,f_2^*$, we have
\[
(V^*)^{A^*}=ke_3^*\oplus kf_2^*,\qquad N_A^*V^*=ke_3^*.
\]
Thus
\[
\widehat H^0(C_3,V^*)
=
\frac{ke_3^*\oplus kf_2^*}{ke_3^*}\simeq k,
\]
and the class of $\mu=be_3^*+cf_2^*$ is represented by $cf_2^*$.
The component $b$ on $M_3^*$ translates the nonvanishing set when
$c=0$, whereas a nonzero component $c$ on $M_2^*$ makes the
indicator identically zero. The distinction between the two
indecomposable modules is therefore visible in the effect of the
twist.

%%%%%%%%%%%%%%%%%%%%%%%%%%%%%%%%%%%%%%%%%%%%%%%%%%%%%%%%%%%%
\section{Gelfand triples for finite abelian groups and
twisted indicators}
\label{sec:abelian-gelfand}
%%%%%%%%%%%%%%%%%%%%%%%%%%%%%%%%%%%%%%%%%%%%%%%%%%%%%%%%%%%%

Throughout this section, $G$ is finite abelian. We study the
generalized Frobenius--Schur indicators in terms of the Gelfand
triple or twisted Gelfand pair \cite{Macdonald} associated with the $\tau$-embedding. In particular, we
compare the basis of the Hecke algebra obtained from the
irreducible decomposition of an induced representation with the
basis obtained from double cosets, following the method of
\cite[\S3]{Mizukawa}. For the ordinary diagonal subgroup and
the action of $S_r$, including the case of a nonabelian base
group, see Benson and Ratcliff \cite{BensonRatcliff}.

We first describe the decomposition and the spherical functions
for arbitrary $r\geq2$. When $r$ is prime, we relate the indicator
to the number of constituents of each degree.

\subsection{The twisted diagonal, a linear character, and the Hecke algebra}
\label{subsec:ab-setting}

Let $\tau\in\Aut(G)$ satisfy $\tau^r=1$. 
%Write $B=G^r$ and define
Define
\[
\sigma(x_0,\ldots,x_{r-1})=(x_1,\ldots,x_{r-1},x_0).
\]
Let $C_r=\langle a\mid a^r=1\rangle$ act on $B$ by
$axa^{-1}=\sigma(x)$. Put
\[
d_\tau(g)=(g,\tau(g),\ldots,\tau^{r-1}(g)),\qquad
D=D_\tau=d_\tau(G).
\]
Since $\sigma(d_\tau(g))=d_\tau(\tau(g))$, the twisted diagonal
subgroup $D$ is $\sigma$-stable. Write
\[
W=G^r\rtimes C_r=G\wr C_r,\qquad K=D\rtimes C_r.
\]
The embedding in Section~\ref{sec:cyclic-tensor} identifies $K$
with $G_\tau(r)$.

Let $\xi\in\widehat G$ satisfy $\xi\circ\tau=\xi$. Define the
linear character $\xi_D$ of $D$ by $\xi_D(d_\tau(g))=\xi(g)$
and extend it to the linear character
\[
\Xi(d_\tau(g),a^j)=\xi(g)
\]
of $K$. Thus $\Xi|_D=\xi_D$ and $\Xi|_{C_r}=1$.

Consider the idempotent
\[
e_\Xi=\frac1{|K|}\sum_{k\in K}\overline{\Xi(k)}\,k
\]
in $\C[W]$ and the Hecke algebra
\[
\mathcal H_\Xi(W,K)=e_\Xi\C[W]e_\Xi.
\]
Set
\[
e_{\xi_D}=\frac1{|D|}\sum_{d\in D}\overline{\xi_D(d)}\,d,
\qquad e_r=\frac1r\sum_{j=0}^{r-1}a^j.
\]
The $\sigma$-invariance of $\xi_D$ implies that $e_{\xi_D}$
commutes with $e_r$, and
\begin{equation}
e_\Xi=e_{\xi_D}e_r.
\label{eq:ab-idempotent-factorization}
\end{equation}

\subsection{Decomposition of the induced representation}
\label{subsec:ab-induced}

Identify $\widehat{G^r}$ with $(\widehat G)^r$ by
writing
\[
\theta(x_0,\ldots,x_{r-1})=\prod_{i=0}^{r-1}\chi_i(x_i)
\quad\text{for }\theta=(\chi_0,\ldots,\chi_{r-1}).
\]

\begin{definition}
Let $X_\xi$ be the set of irreducible characters of $G^r$ whose
restriction to $D$ is $\xi_D$. Explicitly,
\begin{align}
X_\xi
&=\{\theta\in\widehat G^r:\theta|_D=\xi_D\}\notag\\
&=\left\{(\chi_0,\ldots,\chi_{r-1})\in(\widehat G)^r:
  \prod_{i=0}^{r-1}\chi_i(\tau^i(g))=\xi(g)
  \ \text{for all }g\in G\right\}.
\label{eq:ab-spectral-parameters}
\end{align}
\end{definition}

Once $\chi_1,\ldots,\chi_{r-1}$ have been chosen, the defining
condition determines $\chi_0$ uniquely. Hence
\begin{equation}
|X_\xi|=|G|^{r-1}.
\label{eq:ab-size-X}
\end{equation}

The action of $C_r$ on $\widehat G^r$ is given by
$a\cdot\theta=\theta\circ\sigma^{-1}$. Indeed,
\[
(\theta\circ\sigma^{-1})(x_0,\ldots,x_{r-1})
=
\chi_0(x_{r-1})\chi_1(x_0)\cdots\chi_{r-1}(x_{r-2}),
\]
so in coordinates
\[
a\cdot(\chi_0,\ldots,\chi_{r-1})
=(\chi_1,\ldots,\chi_{r-1},\chi_0).
\]
If $\theta\in X_\xi$, then
\[
(a\cdot\theta)(d_\tau(g))
=\theta(d_\tau(\tau^{-1}(g)))
=\xi(\tau^{-1}(g))
=\xi(g).
\]
Thus $X_\xi$ is stable under this action.

For each orbit $\mathcal O\subseteq X_\xi$, let $U_{\mathcal O}$
be the vector space with basis $\{u_\theta:\theta\in\mathcal O\}$.
Set
\[
\Pi_{\mathcal O}(x)u_\theta=\theta(x)u_\theta\quad(x\in G^r),
\qquad
\Pi_{\mathcal O}(a)u_\theta=u_{a\cdot\theta}.
\]
These operators define a representation $\Pi_{\mathcal O}$ of $W$.

\begin{theorem}[Multiplicity-free decomposition]
\label{thm:ab-multiplicity-free}
The representations $\Pi_{\mathcal O}$ are irreducible and
pairwise inequivalent for distinct orbits. Moreover,
\begin{equation}
\operatorname{Ind}_K^W\Xi
\simeq\bigoplus_{\mathcal O\in C_r\backslash X_\xi}\Pi_{\mathcal O},
\qquad
\dim_\C\Pi_{\mathcal O}=|\mathcal O|.
\label{eq:ab-induced-decomposition}
\end{equation}
In particular, $(W,K,\Xi)$ is a Gelfand triple.
\end{theorem}

\begin{proof}
Realize the induced representation as the left $W$-module
$\mathcal V_\xi=\C[W]e_\Xi$. Since $\Xi|_{C_r}=1$, we have
$a^je_\Xi=e_\Xi$, and hence
\[
\mathcal V_\xi=\C[G^r]e_\Xi.
\]
By \eqref{eq:ab-idempotent-factorization}, the map
\[
\phi:\C[G^r]e_{\xi_D}\longrightarrow\mathcal V_\xi,
\qquad z\longmapsto ze_r
\]
is a $G^r$-module homomorphism. It is surjective because
$\phi(be_{\xi_D})=be_{\xi_D}e_r=be_\Xi$ for $b\in\C[G^r]$.
For injectivity, write $z=\sum_{x\in G^r}c_xx$. Then
\[
ze_r=\frac1r\sum_{x\in G^r}\sum_{j=0}^{r-1}c_x(x,a^j).
\]
The coefficient of the basis element $(x,a^j)$ is $c_x/r$.
Thus $ze_r=0$ implies that every $c_x$ is zero. It follows that
$\phi$ is a $G^r$-module isomorphism.

For each $\theta\in\widehat G^r$, put
\[
f_\theta=\frac1{|G^r|}\sum_{x\in G^r}\overline{\theta(x)}\,x.
\]
Since $G^r$ is abelian, these are the mutually orthogonal primitive
idempotents of $\C[G^r]$, with
\[
\sum_{\theta\in\widehat G^r}f_\theta=1,\qquad
xf_\theta=\theta(x)f_\theta\quad(x\in G^r).
\]
Character orthogonality therefore gives
\begin{align*}
e_{\xi_D}f_\theta
&=\frac1{|D|}\sum_{d\in D}
  \overline{\xi_D(d)}\,\theta(d)f_\theta\\
&=\langle\theta|_D,\xi_D\rangle_D f_\theta
=
\begin{cases}
f_\theta,&\theta\in X_\xi,\\
0,&\theta\notin X_\xi.
\end{cases}
\end{align*}
Thus, in the group algebra $\C[G^r]$,
\[
e_{\xi_D}=\sum_{\theta\in X_\xi}f_\theta,
\qquad
\C[G^r]e_{\xi_D}
=
\bigoplus_{\theta\in\widehat G^r}\C f_\theta e_{\xi_D}
=
\bigoplus_{\theta\in X_\xi}\C f_\theta .
\]
For $\theta\in X_\xi$,
\[
\phi(f_\theta)=f_\theta e_r
=f_\theta e_{\xi_D}e_r=f_\theta e_\Xi.
\]
Taking the image under $\phi$ gives the $G^r$-module decomposition
\[
\mathcal V_\xi=\bigoplus_{\theta\in X_\xi}\C f_\theta e_\Xi,
\]
where $\C f_\theta e_\Xi$ is a one-dimensional $G^r$-module with
character $\theta$.

Next consider the action of $a$. Since
$(a\cdot\theta)(x)=\theta(\sigma^{-1}(x))$, we have
\begin{align*}
af_\theta a^{-1}
&=\frac1{|G^r|}\sum_{x\in G^r}\overline{\theta(x)}\,\sigma(x)\\
&=\frac1{|G^r|}\sum_{y\in G^r}\overline{\theta(\sigma^{-1}(y))}\,y
=f_{a\cdot\theta}.
\end{align*}
Using $ae_\Xi=e_\Xi$, we obtain
\[
a(f_\theta e_\Xi)
=(af_\theta a^{-1})(ae_\Xi)=f_{a\cdot\theta}e_\Xi.
\]
Thus for each orbit $\mathcal O$, the space
$\bigoplus_{\theta\in\mathcal O}\C f_\theta e_\Xi$ is a
$W$-submodule, and $u_\theta\mapsto f_\theta e_\Xi$ identifies it
with $U_{\mathcal O}$.

To prove irreducibility, let $U$ be a nonzero $W$-submodule of
$U_{\mathcal O}$ and take a nonzero vector
$u=\sum_{\theta\in\mathcal O}c_\theta u_\theta$ in $U$.
Choose $\theta_1$ with $c_{\theta_1}\neq0$. By character
orthogonality,
\[
f_{\theta_1}u=c_{\theta_1}u_{\theta_1}\neq0.
\]
Hence $\C u_{\theta_1}\subseteq U$. Transitivity of $C_r$ on
$\mathcal O$ gives $\C u_\theta\subseteq U$ for every
$\theta\in\mathcal O$. Therefore $U=U_{\mathcal O}$.
Finally, distinct orbits give different sets of characters upon
restriction to $G^r$, so their representations are inequivalent.
This proves \eqref{eq:ab-induced-decomposition}.
\end{proof}

Since the induced representation is multiplicity-free, the dimension
of its Hecke algebra is the number of its irreducible constituents.

\begin{corollary}
\label{cor:ab-Hecke-dimension}
The algebra $\mathcal H_\Xi(W,K)$ is commutative, and
\[
\dim_\C\mathcal H_\Xi(W,K)=|C_r\backslash X_\xi|.
\]
\end{corollary}

The corresponding basis of the Hecke algebra can be given
explicitly. For $\mathcal O\in C_r\backslash X_\xi$, put
\begin{equation}
E_{\mathcal O}
=
\left(\sum_{\theta\in\mathcal O}f_\theta\right)e_\Xi.
\label{eq:ab-primitive-idempotent}
\end{equation}
The orbit sum $\sum_{\theta\in\mathcal O}f_\theta$ is central
in $\C[W]$. Hence
\[
E_{\mathcal O}E_{\mathcal O'}
=\delta_{\mathcal O,\mathcal O'}E_{\mathcal O},
\qquad
\sum_{\mathcal O}E_{\mathcal O}=e_\Xi.
\]
Each $E_{\mathcal O}$ is nonzero. By
Corollary~\ref{cor:ab-Hecke-dimension}, these elements form the
complete set of primitive idempotents of $\mathcal H_\Xi(W,K)$.

\subsection{The double-coset basis of the Hecke algebra}
\label{subsec:ab-double-cosets}

We now examine $\mathcal H_\Xi(W,K)$ from the double-coset side.
Since $G^r$ is abelian and $D$ is $\sigma$-stable, $D$ is normal
in $W$. Set $Q=G^r/D$. Then $W/D\simeq Q\rtimes C_r$ and
$K/D\simeq C_r$, giving a bijection
\begin{equation}
K\backslash W/K\simeq C_r\backslash Q.
\label{eq:ab-double-coset-orbits}
\end{equation}
For $x\in G^r$, put $Z_x=e_\Xi x e_\Xi$. Since $a^je_\Xi=e_\Xi$,
the elements $Z_x$ span the Hecke algebra. Some of them may be
zero when $\Xi$ is nontrivial.

Let
\[
S_x=\{a^j\in C_r:\sigma^j(x)D=xD\}
\]
be the stabilizer of $xD$ in $Q$. If $a^j\in S_x$, then
$x^{-1}\sigma^j(x)\in D$, and there is a unique $g(j,x)\in G$
such that
\begin{equation}
x^{-1}\sigma^j(x)=d_\tau(g(j,x)).
\label{eq:ab-stabilizer-cocycle}
\end{equation}

\begin{definition}
The $C_r$-orbit of $xD\in Q$ is called \emph{$\xi$-compatible} if
\[
\xi(g(j,x))=1\qquad\text{for every }a^j\in S_x.
\]
\end{definition}

This condition is independent of both choices of representative.
First, replacing $x$ by $xd_\tau(h)$ replaces $g(j,x)$ by
$h^{-1}g(j,x)\tau^j(h)$. Since $\xi\circ\tau=\xi$, this does not
change $\xi(g(j,x))$.

Second, because $\sigma^i$ and $\sigma^j$ commute,
\[
\sigma^j(\sigma^i(x)D)=\sigma^i(x)D
\quad\Longleftrightarrow\quad
\sigma^j(x)D=xD.
\]
Hence $S_{\sigma^i(x)}=S_x$. For $a^j\in S_x$,
\begin{align*}
d_\tau(g(j,\sigma^i(x)))
&=(\sigma^i(x))^{-1}\sigma^j(\sigma^i(x))
 =\sigma^i\bigl(x^{-1}\sigma^j(x)\bigr)\\
&=\sigma^i(d_\tau(g(j,x)))=d_\tau(\tau^i(g(j,x))).
\end{align*}
The injectivity of $d_\tau$ implies
$g(j,\sigma^i(x))=\tau^i(g(j,x))$, so
\[
\xi(g(j,\sigma^i(x)))=\xi(\tau^i(g(j,x)))=\xi(g(j,x)).
\]

\begin{proposition}[Nonvanishing of a double-coset element]
\label{prop:ab-double-coset-nonzero}
\label{prop: dcnonvan}
For $x\in G^r$, the element $Z_x$ is nonzero if and only if the
$C_r$-orbit of $xD$ is $\xi$-compatible.
\end{proposition}

\begin{proof}
Let $a^j\in S_x$. Since $a^je_\Xi=e_\Xi a^j=e_\Xi$,
\[
Z_x=e_\Xi\sigma^j(x)e_\Xi
=e_\Xi x d_\tau(g(j,x))e_\Xi
=\xi(g(j,x))Z_x.
\]
Thus $Z_x=0$ if $\xi(g(j,x))\neq1$ for some $a^j\in S_x$.

Conversely, suppose that $\xi(g(j,x))=1$ for every $a^j\in S_x$.
We compute the coefficient of $x$ in
\[
Z_x=\frac1{|K|^2}
\sum_{k_1,k_2\in K}\overline{\Xi(k_1)\Xi(k_2)}\,k_1xk_2.
\]
Write $k_1=(d,a^j)$. Since $G^r$ is abelian,
\[
x^{-1}k_1x=(d\,x^{-1}\sigma^j(x),a^j)
\]
belongs to $K$ if and only if $a^j\in S_x$. In that case,
\[
x^{-1}k_1x=(d\,d_\tau(g(j,x)),a^j).
\]
The equation $k_1xk_2=x$ determines $k_2$ by
$k_2^{-1}=x^{-1}k_1x$, and consequently
\[
\overline{\Xi(k_1)\Xi(k_2)}=\xi(g(j,x)).
\]
The coefficient of $x$ is therefore
\[
\frac{|D|}{|K|^2}\sum_{a^j\in S_x}\xi(g(j,x))
=\frac{|D|\,|S_x|}{|K|^2}>0.
\]
Thus $Z_x\neq0$.
\end{proof}

\begin{theorem}[Double-coset basis]
\label{thm:ab-double-coset-basis}
Choose one representative $xD$ from each $\xi$-compatible
$C_r$-orbit in $G^r/D$. For each selected coset, fix a representative
$x\in G^r$, and let $\mathcal R_\xi$ be the set of elements so
obtained. Then
\[
\{Z_x=e_\Xi x e_\Xi:x\in\mathcal R_\xi\}
\]
is a basis of $\mathcal H_\Xi(W,K)$. In particular,
\begin{equation}
|C_r\backslash X_\xi|
=
\#\{\text{$\xi$-compatible $C_r$-orbits in }Q=G^r/D\}.
\label{eq:ab-two-bases-count}
\end{equation}
\end{theorem}

\begin{proof}
The elements $Z_x$, $x\in G^r$, span the Hecke algebra. Elements
arising from the same double coset differ by a nonzero character
factor. By Proposition~\ref{prop:ab-double-coset-nonzero},
incompatible orbits contribute zero. The displayed set therefore
spans the algebra. Its elements are nonzero and have disjoint
supports in the group algebra, since they correspond to distinct
double cosets. They are thus linearly independent.
Comparing dimensions with Corollary~\ref{cor:ab-Hecke-dimension}
gives \eqref{eq:ab-two-bases-count}.
\end{proof}

\subsection{Spherical functions and the change of basis}
\label{subsec:ab-spherical-functions}

Following \cite{Mizukawa}, we identify each group algebra element
with its coefficient function. More precisely, for
$\mathcal O\in C_r\backslash X_\xi$, define the $\Xi$-spherical
function $\omega_{\mathcal O}^{\Xi}$ associated with
$E_{\mathcal O}$ by the normalization
\begin{equation}
E_{\mathcal O}
=
\frac{|\mathcal O|}{|W|}
\sum_{w\in W}\omega_{\mathcal O}^{\Xi}(w)\,w.
\label{eq:ab-spherical-normalization}
\end{equation}
See also \cite{Macdonald} for the spherical function terminology.

\begin{proposition}[Explicit spherical functions]
\label{prop:ab-spherical-formula}
For $\mathcal O\in C_r\backslash X_\xi$, $x\in G^r$, and $0\leq j<r$,
\begin{equation}
\omega_{\mathcal O}^{\Xi}(xa^j)
=
\frac1{|\mathcal O|}\sum_{\theta\in\mathcal O}\overline{\theta(x)}.
\label{eq:ab-spherical-orbit-sum}
\end{equation}
In particular, $\omega_{\mathcal O}^{\Xi}(1)=1$, and
\[
\omega_{\mathcal O}^{\Xi}(k_1wk_2)
=
\overline{\Xi(k_1)\Xi(k_2)}\,\omega_{\mathcal O}^{\Xi}(w)
\qquad(k_1,k_2\in K).
\]
\end{proposition}

\begin{proof}
For $\theta\in X_\xi$, the idempotent $f_\theta$ satisfies
$f_\theta e_{\xi_D}=f_\theta$. Hence
\[
E_{\mathcal O}=\left(\sum_{\theta\in\mathcal O}f_\theta\right)e_r
=
\frac1{r|G^r|}\sum_{x\in G^r}\sum_{j=0}^{r-1}
\left(\sum_{\theta\in\mathcal O}\overline{\theta(x)}\right)xa^j.
\]
Since $|W|=r|G^r|$, comparison with
\eqref{eq:ab-spherical-normalization} gives
\eqref{eq:ab-spherical-orbit-sum}. The normalization at $1$
follows from $\theta(1)=1$. Finally, comparing coefficients in
\[
kE_{\mathcal O}=E_{\mathcal O}k=\Xi(k)E_{\mathcal O}
\qquad(k\in K)
\]
gives the stated transformation law.
\end{proof}

\begin{remark}
Realize $\Pi_{\mathcal O}$ as a unitary representation and let
$P_\Xi$ be the projection onto its $\Xi$-isotypic subspace.
Our convention gives
\[
\omega_{\mathcal O}^{\Xi}(w)
=
\Tr\bigl(\Pi_{\mathcal O}(w^{-1})P_\Xi\bigr).
\]
Thus our spherical function is the complex conjugate of the one
defined using $\Tr(\Pi_{\mathcal O}(w)P_\Xi)$.
\end{remark}

\begin{proposition}[Change of basis]
\label{prop:ab-change-of-basis}
For every $x\in G^r$,
\begin{equation}
Z_x=
\sum_{\mathcal O\in C_r\backslash X_\xi}
\overline{\omega_{\mathcal O}^{\Xi}(x)}\,E_{\mathcal O}.
\label{eq:ab-change-of-basis}
\end{equation}
Thus, upon choosing representatives of the $\xi$-compatible double
cosets, the conjugate spherical function values give the
coefficients of the double-coset basis in the primitive idempotent
basis.
\end{proposition}

\begin{proof}
Make the basis $\{u_\theta\}_{\theta\in\mathcal O}$ of
$U_{\mathcal O}$ orthonormal. Each $d\in D$ acts as the scalar
$\xi_D(d)$, and $a$ permutes the basis transitively. Since
$\Xi|_{C_r}=1$, the $\Xi$-relative invariant subspace is the line
spanned by
\[
u_{\mathcal O}
=\frac1{\sqrt{|\mathcal O|}}\sum_{\theta\in\mathcal O}u_\theta.
\]
The idempotent $e_{\xi_D}$ acts as the identity on $U_{\mathcal O}$,
so $e_\Xi=e_{\xi_D}e_r$ acts as $e_r$. For $\theta\in\mathcal O$,
\[
e_ru_\theta
=\frac1r\sum_{j=0}^{r-1}u_{a^j\cdot\theta}
=\frac1{|\mathcal O|}\sum_{\theta'\in\mathcal O}u_{\theta'}
=\frac1{\sqrt{|\mathcal O|}}u_{\mathcal O}.
\]
It follows that
\begin{align*}
Z_xu_{\mathcal O}
&=e_\Xi x e_\Xi u_{\mathcal O}=e_r x u_{\mathcal O}\\
&=\frac1{\sqrt{|\mathcal O|}}
   \sum_{\theta\in\mathcal O}\theta(x)e_r u_\theta\\
&=\left(\frac1{|\mathcal O|}
        \sum_{\theta\in\mathcal O}\theta(x)\right)u_{\mathcal O}
 =\overline{\omega_{\mathcal O}^{\Xi}(x)}\,u_{\mathcal O}.
\end{align*}
Expand $Z_x$ in the primitive idempotent basis:
\[
Z_x=\sum_{\mathcal P\in C_r\backslash X_\xi}
c_{\mathcal P}(x)E_{\mathcal P}.
\]
Since $E_{\mathcal P}u_{\mathcal O}
=\delta_{\mathcal P,\mathcal O}u_{\mathcal O}$, applying both
sides to $u_{\mathcal O}$ gives
$c_{\mathcal O}(x)=\overline{\omega_{\mathcal O}^{\Xi}(x)}$,
as required.
\end{proof}

\begin{corollary}[Orthogonality]
\[
\frac1{|W|}\sum_{w\in W}
\omega_{\mathcal O}^{\Xi}(w)
\overline{\omega_{\mathcal O'}^{\Xi}(w)}
=
\frac{\delta_{\mathcal O,\mathcal O'}}{|\mathcal O|}.
\]
\end{corollary}

\begin{proof}
Substitute \eqref{eq:ab-spherical-orbit-sum} and use character
orthogonality on $G^r$.
\end{proof}

\subsection{Fixed points and generalized Frobenius--Schur indicators}
\label{subsec:ab-indicator-fixed-orbits}

We now identify the part of the decomposition for
$W=G^r\rtimes C_r$ and $K=D_\tau\rtimes C_r$ detected by the
Frobenius--Schur indicator.

Since $G$ is abelian, $N_\tau(g)=g\tau(g)\cdots\tau^{r-1}(g)$
defines an endomorphism of $G$. For $\chi\in\widehat G$,
$\chi\circ N_\tau$ is therefore a linear character. The full-cycle
indicator is
\[
\nu_1^\xi(\chi)
=\frac1{|G|}\sum_{g\in G}\chi(N_\tau(g))\overline{\xi(g)}.
\]
Character orthogonality gives
\begin{equation}
\nu_1^\xi(\chi)
=
\begin{cases}
1,&\chi\circ N_\tau=\xi,\\
0,&\chi\circ N_\tau\neq\xi.
\end{cases}
\label{eq:ab-indicator-evaluation}
\end{equation}
A $C_r$-fixed point in $X_\xi$ must be diagonal. Such a tuple
$(\chi,\ldots,\chi)$ belongs to $X_\xi$ if and only if
\[
\prod_{i=0}^{r-1}\chi(\tau^i(g))
=\chi(N_\tau(g))=\xi(g)
\qquad\text{for all }g\in G.
\]

\begin{theorem}[The indicator and one-dimensional constituents]
\label{thm:ab-indicator-fixed}
The map $\chi\mapsto(\chi,\ldots,\chi)$ is a bijection from
$\{\chi\in\widehat G:\nu_1^\xi(\chi)=1\}$ onto $X_\xi^{C_r}$.
Consequently, the number $F_\xi$ of one-dimensional irreducible
constituents of $\operatorname{Ind}_K^W\Xi$ is
\begin{equation}
F_\xi=\sum_{\chi\in\widehat G}\nu_1^\xi(\chi)=|X_\xi^{C_r}|.
\label{eq:ab-F-xi}
\end{equation}
\end{theorem}

\begin{proof}
The bijection follows from the characterization of fixed points
and \eqref{eq:ab-indicator-evaluation}. By
Theorem~\ref{thm:ab-multiplicity-free}, the constituent
corresponding to $\mathcal O$ has dimension $|\mathcal O|$.
Thus the one-dimensional constituents correspond precisely to
singleton orbits.
\end{proof}

These one-dimensional constituents are the cyclic tensor
representations $R_{\chi,0}$ of Section~\ref{sec:cyclic-tensor}
for which $\chi\circ N_\tau=\xi$. Indeed, $\chi$ is linear, so
\[
R_{\chi,k}(d_\tau(g),a^j)
=\chi(N_\tau(g))\zeta_r^{jk}.
\]
Consequently,
\begin{equation}
m(\chi,k,\Xi)
=
\begin{cases}
\nu_1^\xi(\chi),&k=0,\\
0,&k\neq0.
\end{cases}
\label{eq:ab-diagonal-multiplicity}
\end{equation}
For abelian $G$, the indicator therefore does not test whether the
induced representation exists. It detects its diagonal cyclic
tensor constituents, which are exactly its one-dimensional
constituents.

\subsection{Comparison of the two bases in prime order}
\label{subsec:ab-prime-comparison}

Suppose that $r=p$ is prime. At this stage we impose no condition
relating $p$ to the order of $G$. Since every $C_p$-orbit has
length $1$ or $p$, the irreducible constituents of
$\operatorname{Ind}_K^W\Xi$ have dimension $1$ or $p$.

\begin{theorem}[Constituent counts and the dimension of the Hecke algebra]
\label{thm:ab-prime-degree-count}
Let $F_\xi$ be the number of one-dimensional constituents of
$\operatorname{Ind}_K^W\Xi$. The number of its $p$-dimensional
constituents is
\[
\frac{|G|^{p-1}-F_\xi}{p}.
\]
Consequently,
\begin{equation}
\dim_\C\mathcal H_\Xi(W,K)
=
\frac{|G|^{p-1}+(p-1)F_\xi}{p}.
\label{eq:ab-prime-Hecke-dimension}
\end{equation}
\end{theorem}

\begin{proof}
Of the $|G|^{p-1}$ points of $X_\xi$, exactly $F_\xi$ are fixed.
The others lie in orbits of length $p$. The result follows from
Theorem~\ref{thm:ab-multiplicity-free}.
\end{proof}

We next compute the same dimension from the double-coset basis.

\begin{proposition}[Fixed points in the quotient group]
\label{prop:ab-fixed-double-cosets}
There is a bijection between $\ker N_\tau$ and the set of
$C_p$-fixed points of $Q=G^p/D_\tau$. Explicitly, for
$g\in\ker N_\tau$, define $x_g$ by
\[
(x_g)_0=1,\qquad
(x_g)_i=g\tau(g)\cdots\tau^{i-1}(g)
\quad(1\leq i<p).
\]
Then the bijection is $g\mapsto x_gD_\tau$. The corresponding
singleton orbit is $\xi$-compatible if and only if $\xi(g)=1$.
\end{proposition}

\begin{proof}
If $N_\tau(g)=1$, then
\[
x_gd_\tau(g)
=(g,g\tau(g),\ldots,N_\tau(g))=\sigma(x_g).
\]
Hence $x_gD_\tau$ is fixed. Conversely, each coset in $Q$ has a
unique representative with zeroth coordinate $1$. Write it as
$x=(1,x_1,\ldots,x_{p-1})$. If $xD_\tau$ is fixed, there is a
unique $g\in G$ such that $\sigma(x)=xd_\tau(g)$. Comparing
coordinates gives
\[
x_1=g,\quad x_2=g\tau(g),\quad\ldots,\quad
x_{p-1}=g\tau(g)\cdots\tau^{p-2}(g),
\]
and the last coordinate gives $N_\tau(g)=1$. This proves the
bijection.

The stabilizer of $x_gD_\tau$ is all of $C_p$. Since
$\sigma(x_g)=x_gd_\tau(g)$, compatibility for the generator
requires $\xi(g)=1$. Conversely, $\xi(\tau^i(g))=\xi(g)$ for all
$i$, so this condition implies compatibility for every power of
the generator.
\end{proof}

\begin{corollary}[Counting the two bases]
\label{cor:ab-prime-basis-comparison}
For $r=p$,
\begin{equation}
(p-1)\sum_{\chi\in\widehat G}\nu_1^\xi(\chi)
=
p\,|\ker N_\tau\cap\ker\xi|-|\ker N_\tau|.
\label{eq:ab-prime-basis-identity}
\end{equation}
\end{corollary}

\begin{proof}
Every nonsingleton orbit in $Q$ has length $p$. Its stabilizer is
trivial, so it is $\xi$-compatible. By
Proposition~\ref{prop:ab-fixed-double-cosets}, the number of
elements in the double-coset basis is therefore
\begin{equation}
|\ker N_\tau\cap\ker\xi|
+\frac{|G|^{p-1}-|\ker N_\tau|}{p}.
\label{eq:ab-geometric-dimension}
\end{equation}
Equations~\eqref{eq:ab-prime-Hecke-dimension} and
\eqref{eq:ab-geometric-dimension} give the dimension of the same
Hecke algebra. Equating them proves the identity.
\end{proof}

\begin{remark}
The second orthogonality relation for characters also gives a
direct expression for $F_\xi$:
\begin{align*}
F_\xi
&=\sum_{\chi\in\widehat G}\nu_1^\xi(\chi)\\
&=\frac1{|G|}\sum_{g\in G}\overline{\xi(g)}
  \sum_{\chi\in\widehat G}\chi(N_\tau(g))\overline{\chi(1)}\\
&=\sum_{g\in\ker N_\tau}\overline{\xi(g)}.
\end{align*}
Here $\chi(1)=1$ for every $\chi\in\widehat G$. Hence
\[
F_\xi=
\begin{cases}
|\ker N_\tau|,&\xi|_{\ker N_\tau}=1,\\
0,&\xi|_{\ker N_\tau}\neq1.
\end{cases}
\]
The comparison of bases interprets this value in terms of fixed
points on the character side and compatible double cosets on the
group side.
\end{remark}

\begin{example}[$p=2$ and $\tau=1$]
Here $N_\tau(g)=g^2$ and $\ker N_\tau=\{g\in G:g^2=1\}$. Moreover,
\[
\nu_1^\xi(\chi)=1\quad\Longleftrightarrow\quad\chi^2=\xi.
\]
For $g\in\ker N_\tau$, we have $\xi(g)^2=\xi(g^2)=1$.
Thus $\ker N_\tau\cap\ker\xi$ consists of the elements of
$\ker N_\tau$ at which $\xi$ takes the value $1$, and its
complement in $\ker N_\tau$ consists of those at which $\xi$
takes the value $-1$. Equation~\eqref{eq:ab-prime-basis-identity}
therefore becomes
\[
\#\{\chi\in\widehat G:\chi^2=\xi\}
=
|\ker N_\tau|
-2\,\#\{g\in\ker N_\tau:\xi(g)=-1\}.
\]
This is the abelian case of the basis comparison in
\cite[\S3]{Mizukawa}.
\end{example}

\subsection{The linear algebra model revisited}
\label{subsec:ab-linear-application}

We now apply the preceding results to the linear algebra model.
Let $k=\F_q$ have characteristic $p$, and let $V$ be an
$n$-dimensional $k$-vector space. Assume that $A^p=I$ and take
\[
G=(V,+),\qquad \tau=A,\qquad r=p.
\]
For $\mu\in(V^*)^{A^*}$, set $\xi(v)=\xi_\mu(v)=\psi_q(\mu(v))$.

Under the isomorphism $V^*\simeq\widehat V$,
$\lambda\mapsto\psi_q\circ\lambda$, restriction of characters to
the twisted diagonal
\[
d_A:V\longrightarrow V^p,\qquad
v\longmapsto(v,Av,\ldots,A^{p-1}v)
\]
corresponds to the dual map
\[
d_A^*:(V^*)^p\longrightarrow V^*,\qquad
(\lambda_0,\ldots,\lambda_{p-1})
\longmapsto\sum_{i=0}^{p-1}(A^*)^i\lambda_i.
\]
Thus $X_\xi$ in \eqref{eq:ab-spectral-parameters} is identified
with the set
\begin{equation}
X_\mu:=(d_A^*)^{-1}(\mu)
=
\left\{(\lambda_0,\ldots,\lambda_{p-1})\in(V^*)^p:
 \sum_{i=0}^{p-1}(A^*)^i\lambda_i=\mu\right\}.
\label{eq:ab-linear-X}
\end{equation}
Since $d_A^*(\mu,0,\ldots,0)=\mu$, the map $d_A^*$ is surjective.
Thus $X_\mu$ is an affine subspace of dimension $n(p-1)$, and
\[
|X_\mu|=q^{n(p-1)}.
\]
As $A^*\mu=\mu$, the set $X_\mu$ is stable under cyclic
permutation of the coordinates. Its fixed points are the diagonal
tuples $(\lambda,\ldots,\lambda)$ satisfying $N_A^*\lambda=\mu$.
By Theorems~\ref{th:ant} and \ref{thm:ab-indicator-fixed},
the number of these fixed points, equivalently the number of
one-dimensional constituents of the induced representation, is
\begin{equation}
F_\mu:=|X_\mu^{C_p}|
=\sum_{\lambda\in V^*}\nu_A^\mu(\lambda).
\label{eq:ab-linear-fixed-count}
\end{equation}

\begin{corollary}[Modular representations and spherical constituent counts]
\label{cor:ab-linear-degrees}
Let $V\simeq\bigoplus_{s=1}^{p}M_s^{\oplus m_s}$ be the
indecomposable decomposition of $V$ as a $k[C_p]$-module. Then
\[
F_\mu=
\begin{cases}
q^{n-m_p},&[\mu]=0\text{ in }\widehat H^0(C_p,V^*),\\
0,&[\mu]\neq0\text{ in }\widehat H^0(C_p,V^*).
\end{cases}
\]
Let $\Xi_\mu$ denote the extension of $\xi_\mu$ to $K$ that is
trivial on $C_p$. The number of $p$-dimensional constituents of
$\operatorname{Ind}_K^W\Xi_\mu$ is
\[
\frac{q^{n(p-1)}-F_\mu}{p}.
\]
Consequently,
\[
\dim_\C\mathcal H_{\Xi_\mu}(W,K)
=
\begin{cases}
\dfrac{q^{n(p-1)}+(p-1)q^{n-m_p}}{p},&[\mu]=0,\\[3mm]
\dfrac{q^{n(p-1)}}{p},&[\mu]\neq0.
\end{cases}
\]
\end{corollary}

\begin{proof}
The formula for $F_\mu$ follows from Theorem~\ref{tatevan} and
Corollary~\ref{cor:cp-tate-and-count}. The remaining assertions
follow from Theorem~\ref{thm:ab-prime-degree-count}.
\end{proof}

\begin{remark}
The set $X_\mu$ is always nonempty. A nonzero class $[\mu]$ does
not rule out the existence of $\Xi_\mu$-spherical representations.
Rather, it rules out one-dimensional constituents; in this case
every irreducible constituent has dimension $p$.

Thus Corollary~\ref{cor:cp-all-twists} has the following
interpretation: $V$ is projective as a $k[C_p]$-module if and
only if, for every invariant twist, the corresponding induced
representation contains a one-dimensional constituent.
\end{remark}

\subsection{The two bases for \texorpdfstring{$M_3\oplus M_2$}{M3 + M2}}
\label{subsec:ab-mixed-example}

Return to the example of Section~\ref{subsec:cp-mixed-example}.
We have
\[
k=\F_3,\qquad V=M_3\oplus M_2,\qquad n=5,\qquad m_3=1.
\]
Write an $A^*$-invariant twist as
\[
\mu=(0,0,b;0,c),\qquad b,c\in\F_3.
\]
Our earlier calculation gives
\[
F_\mu=\sum_{\lambda\in V^*}\nu_A^\mu(\lambda)
=
\begin{cases}81,&c=0,\\0,&c\neq0.\end{cases}
\qquad
|X_\mu|=3^{10}=59049.
\]
The constituent counts and Hecke algebra dimensions are therefore
\[
\begin{array}{c|r|r|r}
&\text{Degree }1&\text{Degree }3&
  \dim_\C\mathcal H_{\Xi_\mu}(W,K)\\ \hline
c=0    &81&19656&19737\\
c\neq0 & 0&19683&19683
\end{array}
\]
In both cases the induced representation has dimension
$[W:K]=59049$.

We verify these dimensions independently by counting double cosets.
Since
\[
N_A(x_1,x_2,x_3;y_1,y_2)=(x_3,0,0;0,0),
\]
we have $|\ker N_A|=3^4=81$. On $\ker N_A$, the twisting
character is
\[
\xi_\mu(x_1,x_2,0;y_1,y_2)=\omega^{cy_2},
\qquad \omega=\exp(2\pi i/3).
\]
Consequently,
\[
|\ker N_A\cap\ker\xi_\mu|=
\begin{cases}81,&c=0,\\27,&c\neq0.\end{cases}
\]
The quotient group $Q=V^3/D$ has $81$ fixed points and
\[
\frac{59049-81}{3}=19656
\]
nonsingleton orbits. Every nonsingleton orbit is compatible.
The number of double-coset basis elements is therefore
\[
\begin{cases}
19656+81=19737,&c=0,\\
19656+27=19683,&c\neq0,
\end{cases}
\]
in agreement with the dimensions obtained from the irreducible
decomposition.

The fixed points on the character side need not correspond
individually to the compatible fixed points on the group side.
Indeed, when $c\neq0$, there is no fixed point in $X_\mu$, whereas
$Q$ has $27$ compatible singleton orbits. It is the total
cardinalities of the two bases that agree.

Finally, we give an explicit spherical function. If $\mu\neq0$,
then $A^*\mu=\mu$ implies that
\[
\mathcal O_\mu=
\{(\mu,0,0),(0,\mu,0),(0,0,\mu)\}\subset X_\mu
\]
is an orbit of length three. Its spherical function is
\[
\omega_{\mathcal O_\mu}^{\Xi_\mu}(v_0,v_1,v_2)
=
\frac13\bigl(
\overline{\xi_\mu(v_0)}
+\overline{\xi_\mu(v_1)}
+\overline{\xi_\mu(v_2)}
\bigr).
\]
On the other hand, when $c=0$, each $\lambda$ satisfying
$N_A^*\lambda=\mu$ yields a singleton orbit
$\{(\lambda,\lambda,\lambda)\}$, whose spherical function is
\[
\omega_\lambda^{\Xi_\mu}(v_0,v_1,v_2)
=
\overline{\psi_q\bigl(\lambda(v_0+v_1+v_2)\bigr)}.
\]
In this example, the nonvanishing of the indicator computed in
Section~\ref{subsec:cp-mixed-example} is thus realized by the
occurrence of a one-dimensional spherical representation.

%%%%%%%%%%%%%%%%%%%%%%%%%%%%%%%%%%%%%%%%%%%%%%%%%%%%%%%%%%%%

\end{document}